\documentclass[11pt]{amsart}
\usepackage{amsmath,amssymb,amsthm}
\usepackage{booktabs}
\usepackage{enumitem}
\usepackage[margin=1in]{geometry}
\usepackage{hyperref}

\newtheorem{theorem}{Theorem}[section]
\newtheorem{proposition}[theorem]{Proposition}
\newtheorem{lemma}[theorem]{Lemma}
\newtheorem{corollary}[theorem]{Corollary}
\newtheorem{conjecture}[theorem]{Conjecture}
\newtheorem*{maintheorem}{Theorem~A}
\newtheorem*{mainthmB}{Theorem~B}
\theoremstyle{definition}
\newtheorem{definition}[theorem]{Definition}
\newtheorem{remark}[theorem]{Remark}
\newtheorem{example}[theorem]{Example}

\newcommand{\Luc}{\mathcal{L}}
\newcommand{\Adm}{\mathcal{A}}
\newcommand{\one}{\mathbf{1}}
\newcommand{\T}{\mathrm{T}}
\newcommand{\F}{\mathrm{F}}
\newcommand{\ii}{\mathrm{i}}

\title[A habit of a teacher]{A habit of a teacher: an exact formula for a weighted version
and a computer-assisted proof of the original puzzle}

\author{Ryohei Miyadera}

\date{\today}

\begin{document}

\begin{abstract}
A teacher gives a true--false test with $n$ questions. He never presents three
equal answers in a row, and he always presents more true answers than false
ones. A student who knows nothing about the subject wants to maximize the
expected number of correct guesses. For $n \ge 7$ the optimal guess is
$\T,\T,\F,\T,\dots,\T,\F,\T,\T$, that is, ``false'' exactly at the third and at
the $(n-2)$-nd question. This was proved by Kohno in a preprint of more than
forty pages.
We first study a weighted version of the puzzle, in which the teacher chooses
an admissible answer key with probability proportional to the surplus of true
answers. For this version we obtain an exact closed formula in terms of
Fibonacci and Lucas numbers and give a short and complete proof that the optimal
strategy has the same form. The key observation is that a transfer matrix
governing the correlations of the answers has order three.
We then show that both puzzles are governed by one Laurent polynomial
$H_i(z)$: the weighted puzzle is decided by $H_i(1)$, and the original puzzle by
the central coefficient of $H_i(z)$. Writing this coefficient as an integral
over the unit circle and comparing it with $H_i(1)$ by Laplace's method with
explicit error bounds, we give a new and short proof of Kohno's theorem. The
proof is computer-assisted: the error bounds are certified with interval
arithmetic for all $n \ge 243$, and the cases $7 \le n \le 242$ are checked by an
exact computation.
\end{abstract}

\maketitle

\section{Introduction}\label{sec:intro}

The following puzzle goes back to a five-question version in the book of
Hujimura and Tamura~\cite{HT}.

\begin{quote}
A teacher gives a test that consists of $n$ statements; for each statement the
students answer ``true'' or ``false''. The teacher has two habits:
\begin{enumerate}[label=(\roman*)]
\item he never presents three true statements in a row nor three false
statements in a row;
\item he presents more true statements than false ones.
\end{enumerate}
What is the best strategy for students who know nothing about the subject?
\end{quote}

We assume that every answer key consistent with the habits is equally likely.
Then the best strategy is obtained question by question: for the $i$-th question
one answers ``true'' if and only if the number of admissible answer keys whose
$i$-th entry is true exceeds the number of those whose $i$-th entry is false.
For $n = 11$ there are $144$ admissible answer keys, and the numbers of keys
with a true $i$-th entry are
\[
98,\ 83,\ 67,\ 83,\ 80,\ 74,\ 80,\ 83,\ 67,\ 83,\ 98 ,
\]
so that the best strategy is
$\T,\T,\F,\T,\T,\T,\T,\T,\F,\T,\T$. Computer experiments suggest that for every
$n \ge 7$ the best strategy is
\begin{equation}\label{eq:pattern}
\T\,\T\,\F\,\underbrace{\T\cdots\T}_{n-6}\,\F\,\T\,\T ,
\end{equation}
and Kohno~\cite{Kohno} proved this in a preprint of more than forty pages. The purpose of the present article is to explain where the
pattern~\eqref{eq:pattern} comes from and to give a new and short proof.

\subsection*{Main results}
In Section~\ref{sec:setting} we introduce teachers who choose an admissible
answer key with a weight depending on the surplus $d$ of true answers. For the
\emph{proportional teacher}, whose weight is $d$ itself, everything can be
computed exactly.

\begin{maintheorem}[Theorems~\ref{thm:closed} and~\ref{thm:sign}]
Let $W_i(n)$ be the sum of $d(\varepsilon)\varepsilon_i$ over all admissible
answer keys $\varepsilon \in \{1,-1\}^n$. Then
$W_i(n) = 2F_{i-1}F_{n-i} + g(n-i, i-1) + g(i-1, n-i)$, where $g$ is an explicit
function of Fibonacci and Lucas numbers with period three in its first argument.
For $n \ge 7$ we have $W_i(n) < 0$ for $i \in \{3, n-2\}$ and $W_i(n) > 0$ otherwise.
Consequently, the optimal strategy against the proportional teacher
is~\eqref{eq:pattern}.
\end{maintheorem}

The proof of Theorem~A is short and elementary; its key ingredient is a
$2\times 2$ transfer matrix $A$ with $A^3 = I$ (Lemma~\ref{lem:order3}), which
explains the period three that is visible in all numerical data and the special
role of the third question.

\begin{mainthmB}[Kohno~\cite{Kohno}; Theorem~\ref{thm:kohno}]
For every $n \ge 7$, the optimal strategy for the original puzzle
is~\eqref{eq:pattern}, and it is unique.
\end{mainthmB}

Our proof of Theorem~B is based on the following observation
(Theorem~\ref{thm:unified}): there is a symmetric Laurent polynomial $H_i(z)$
such that the original puzzle is decided by the \emph{central coefficient} of
$H_i(z)$, whereas the proportional teacher is decided by the \emph{sum} of its
coefficients, $H_i(1) = W_i(n)/2$. We write the central coefficient as an
integral over the unit circle, and we compare it with $H_i(1)$ by Laplace's
method, using the spectral decomposition of a $4\times 4$ transfer matrix.
All error terms are bounded explicitly; the constants are certified with
interval arithmetic, and the resulting inequality settles every $n \ge 243$
(Theorem~\ref{thm:analytic}). The cases $7 \le n \le 242$ are settled by an exact
integer computation (Proposition~\ref{prop:exact}). The whole computation takes
about thirty seconds on a standard computer.

Finally, in Section~\ref{sec:numerics} we report numerical evidence that the
optimal strategy~\eqref{eq:pattern} does not depend on the weight of the teacher
for large $n$, and we state this as a conjecture.

\section{Setting}\label{sec:setting}

We encode an answer key as a sequence
$\varepsilon = (\varepsilon_1,\dots,\varepsilon_n) \in \{1,-1\}^n$, where
$\varepsilon_j = 1$ means that the $j$-th statement is true, and we write
\[
d(\varepsilon) = \sum_{j=1}^{n} \varepsilon_j
\]
for the surplus of true answers.

\begin{definition}
A sequence $\varepsilon \in \{1,-1\}^n$ is \emph{admissible} if there is no
$j$ with $\varepsilon_j = \varepsilon_{j+1} = \varepsilon_{j+2}$. We denote the
set of admissible sequences of length $n$ by $\Adm_n$.
\end{definition}

Habit~(i) says that the answer key belongs to $\Adm_n$, and habit~(ii) says that
$d(\varepsilon) > 0$. Throughout the article $F_k$ and $\Luc_k$ denote the
Fibonacci and Lucas numbers, with $F_0 = 0$, $F_1 = 1$, $\Luc_0 = 2$ and
$\Luc_1 = 1$, extended to negative indices by the same recurrence; in particular
$F_{-1} = 1$. We put $\varphi = (1+\sqrt5)/2$ and $\psi = -\varphi^{-1}$, so that
$F_k = (\varphi^k - \psi^k)/\sqrt5$ and $\Luc_k = \varphi^k + \psi^k$.

\begin{lemma}\label{lem:count}
$|\Adm_n| = 2F_{n+1}$ for $n \ge 1$.
\end{lemma}

\begin{proof}
An admissible sequence is determined by $\varepsilon_1$ and by its decomposition
into maximal runs, each of length $1$ or $2$. The number of compositions of $n$
into parts $1$ and $2$ is $F_{n+1}$.
\end{proof}

\subsection{Weighted teachers}

Let $w$ be a nonnegative function on the positive integers. A
\emph{$w$-teacher} chooses $\varepsilon \in \Adm_n$ with $d(\varepsilon) > 0$
with probability proportional to $w(d(\varepsilon))$. The original teacher is
the $w$-teacher with $w \equiv 1$, and the \emph{proportional teacher} is the
one with $w(d) = d$. For a $w$-teacher, the probability that the $i$-th
statement is true minus the probability that it is false is a positive multiple
of
\begin{equation}\label{eq:Dw}
D^{w}_i(n) = \sum_{\substack{\varepsilon \in \Adm_n\\ d(\varepsilon) > 0}} w(d(\varepsilon))\, \varepsilon_i .
\end{equation}
Hence the optimal strategy answers ``true'' at question $i$ if
$D^{w}_i(n) > 0$ and ``false'' if $D^{w}_i(n) < 0$; if $D^{w}_i(n) = 0$, both answers
are optimal. We write $D_i(n) = D^{1}_i(n)$ for the original puzzle.

\begin{lemma}[Symmetries]\label{lem:sym}
The maps $\varepsilon \mapsto -\varepsilon$ and
$(\varepsilon_1,\dots,\varepsilon_n) \mapsto (\varepsilon_n,\dots,\varepsilon_1)$
preserve $\Adm_n$. The first one changes the sign of $d$, and the second one
preserves $d$. Consequently $D^{w}_i(n) = D^{w}_{n+1-i}(n)$, and
\begin{equation}\label{eq:halfW}
\sum_{\substack{\varepsilon \in \Adm_n\\ d(\varepsilon) > 0}} d(\varepsilon)\, \varepsilon_i
= \frac12 \sum_{\varepsilon \in \Adm_n} d(\varepsilon)\, \varepsilon_i .
\end{equation}
\end{lemma}

\begin{proof}
The first two statements are clear. Equation~\eqref{eq:halfW} follows from the
fact that $d(\varepsilon)\varepsilon_i$ is invariant under
$\varepsilon \mapsto -\varepsilon$, while the terms with $d(\varepsilon) = 0$
vanish.
\end{proof}

We define
\begin{equation}\label{eq:W}
W_i(n) = \sum_{\varepsilon \in \Adm_n} d(\varepsilon)\, \varepsilon_i
= \sum_{p=1}^{n} \sum_{\varepsilon \in \Adm_n} \varepsilon_i \varepsilon_p ,
\end{equation}
so that the proportional teacher is decided by the sign of $W_i(n)$.

\section{Pair correlations and a transfer matrix of order three}\label{sec:pair}

For $\varepsilon \in \{1,-1\}^n$ we put $\tau_j = \varepsilon_j\varepsilon_{j+1}$
for $1 \le j \le n-1$. Then $\varepsilon$ is admissible if and only if there is
no $j$ with $\tau_j = \tau_{j+1} = 1$, and $\varepsilon$ is determined by
$\varepsilon_1$ and $(\tau_1,\dots,\tau_{n-1})$. Moreover, for $i < p$ we have
$\varepsilon_i \varepsilon_p = \prod_{j=i}^{p-1} \tau_j$. Hence a sum of
$\varepsilon_i\varepsilon_p$ over $\Adm_n$ is twice a weighted count of
sequences $(\tau_j)$ without two consecutive $1$'s, in which every $\tau_j$ with
$i \le j \le p-1$ is weighted by its own value and every other $\tau_j$ by $1$.
We count such sequences with transfer matrices~\cite[Section~4.7]{Stanley}. Let
\[
B = \begin{pmatrix} 1 & 1 \\ 1 & 0 \end{pmatrix},
\qquad
A = \begin{pmatrix} -1 & -1 \\ 1 & 0 \end{pmatrix},
\qquad
e_1 = \begin{pmatrix} 1 \\ 0 \end{pmatrix},
\qquad
\one_2 = (1,\ 1),
\]
where the first coordinate corresponds to $\tau_j = -1$ and the second to
$\tau_j = 1$. Recall that
$B^k = \begin{pmatrix} F_{k+1} & F_k \\ F_k & F_{k-1}\end{pmatrix}$.

\begin{lemma}\label{lem:order3}
$A^2 = \begin{pmatrix} 0 & 1 \\ -1 & -1 \end{pmatrix}$ and $A^3 = I$. The
eigenvalues of $A$ are the primitive cube roots of unity.
\end{lemma}

\begin{proof}
Direct computation; the characteristic polynomial of $A$ is
$\lambda^2 + \lambda + 1$.
\end{proof}

\begin{proposition}\label{prop:pair}
For $1 \le i \le p \le n$,
\[
\sum_{\varepsilon \in \Adm_n} \varepsilon_i \varepsilon_p
= 2\, \one_2\, B^{\,n-p} A^{\,p-i} B^{\,i-1} e_1 .
\]
\end{proposition}

\begin{proof}
We process $\tau_1, \tau_2, \dots, \tau_{n-1}$ from left to right. A vector
$v = (v_-, v_+)^{\mathsf T}$ records the weighted number of initial segments
ending with $\tau_j = -1$ and with $\tau_j = 1$, respectively. Appending
$\tau_{j+1}$ with weight $\alpha$ for the value $-1$ and weight $\beta$ for the
value $1$ maps $v$ to $\bigl(\alpha(v_- + v_+),\ \beta v_-\bigr)^{\mathsf T}$,
which is $Bv$ for $(\alpha,\beta) = (1,1)$ and $Av$ for $(\alpha,\beta) = (-1,1)$.
The initial vector $e_1$ accounts for the empty sequence, there are $i-1$
unweighted steps, $p-i$ weighted steps and $n-p$ unweighted steps, and the final
multiplication by $\one_2$ adds the two cases. The factor $2$ accounts for the
choice of $\varepsilon_1$.
\end{proof}

\begin{remark}\label{rem:heuristic}
For large $i$ and $n-p$, Proposition~\ref{prop:pair} and
Lemma~\ref{lem:order3} show that the correlation
$\sum \varepsilon_i\varepsilon_p$ is asymptotic to
$\frac{2}{5}\varphi^{\,n-t}\, q_t$, where $t = p-i$ and
$q_t = \varphi^2 + 1,\ -\varphi^2,\ -1$ for $t \equiv 0,\ 1,\ 2 \pmod{3}$.
Thus the neighbours at distances $1$ and $2$ are negatively correlated with
$\varepsilon_i$ and the neighbour at distance $3$ is positively correlated with
it. One checks that $\sum_{t\ge1}\varphi^{-t}q_t = -\frac32$, so that the total
correlation of an interior position is $(\varphi^2 + 1) - 3 = \varphi^{-1} > 0$.
The third question is different: on its left it has only the two negatively
correlated neighbours and no positively correlated partner at distance $3$.
This is the heuristic reason for the pattern~\eqref{eq:pattern}.
\end{remark}

\section{The proportional teacher: an exact formula}\label{sec:closed}

For integers $m$ and $x \ge 0$ we define
\begin{equation}\label{eq:g}
g(m,x) =
\begin{cases}
\Luc_{x+1} & \text{if } m \equiv 0 \pmod{3},\\
F_{x-1} & \text{if } m \equiv 1 \pmod{3},\\
-F_{x+3} & \text{if } m \equiv 2 \pmod{3}.
\end{cases}
\end{equation}

\begin{theorem}\label{thm:closed}
Let $n \ge 1$ and $1 \le i \le n$, and put $L = i - 1$ and $M = n - i$. Then
\[
W_i(n) = 2F_L F_M + g(M,L) + g(L,M).
\]
\end{theorem}

\begin{proof}
By~\eqref{eq:W}, Proposition~\ref{prop:pair} and Lemma~\ref{lem:count},
\[
W_i(n) = 2F_{n+1} + \sum_{p > i} \sum_{\varepsilon}\varepsilon_i\varepsilon_p
+ \sum_{p < i} \sum_{\varepsilon}\varepsilon_i\varepsilon_p .
\]
Writing $p = i + t$, the first sum equals $2\,\one_2\,X_M\, B^{L} e_1$, where
$X_M = \sum_{t=1}^{M} B^{M-t} A^{t}$. By the reversal symmetry of
Lemma~\ref{lem:sym}, the second sum is obtained from the first one by
interchanging $L$ and $M$.

The matrices $X_M$ satisfy $X_0 = 0$ and $X_M = B X_{M-1} + A^M$. Let
\[
Z = \begin{pmatrix} 0 & -\tfrac12 \\[2pt] \tfrac12 & \tfrac32 \end{pmatrix}.
\]
A direct computation shows that $ZA - BZ = A$. It follows that
$X_M = Z A^M - B^M Z$, since both sides vanish for $M = 0$ and
\[
Z A^M - B^M Z - B\bigl(ZA^{M-1} - B^{M-1}Z\bigr) = (ZA - BZ)A^{M-1} = A^M .
\]
Therefore
\[
W_i(n) = 2F_{n+1} + 2\rho(L,M) + 2\rho(M,L),
\qquad
\rho(L,M) = \one_2\bigl(ZA^M - B^M Z\bigr) B^{L} e_1 .
\]

We first compute the part involving $A^M$. We have $\one_2 Z = (\tfrac12, 1)$,
$\one_2 ZA = (\tfrac12, -\tfrac12)$ and $\one_2 ZA^2 = (-1, -\tfrac12)$, and
$B^{L}e_1 = (F_{L+1}, F_L)^{\mathsf T}$. Using Lemma~\ref{lem:order3} we obtain
\[
2\,\one_2 ZA^M B^L e_1 =
\begin{cases}
F_{L+1} + 2F_L = \Luc_{L+1} & \text{if } M \equiv 0 \pmod{3},\\
F_{L+1} - F_L = F_{L-1} & \text{if } M \equiv 1 \pmod{3},\\
-2F_{L+1} - F_L = -F_{L+3} & \text{if } M \equiv 2 \pmod{3},
\end{cases}
\]
that is, $2\,\one_2 ZA^M B^L e_1 = g(M,L)$.

It remains to show that
\begin{equation}\label{eq:main}
2F_{n+1} - X - Y = 2F_LF_M,
\qquad
X = 2\,\one_2 B^M Z B^L e_1, \quad Y = 2\,\one_2 B^L Z B^M e_1 .
\end{equation}
Since $\one_2 B^M = (F_{M+2}, F_{M+1})$ and
$Z B^L e_1 = \bigl(-\tfrac12 F_L,\ \tfrac12 (F_{L+1} + 3F_L)\bigr)^{\mathsf T}$,
we have
\[
X = -F_{M+2}F_L + F_{M+1}F_{L+1} + 3F_{M+1}F_L
= F_{L+1}F_{M+1} + 2F_LF_{M+1} - F_LF_M ,
\]
where we used $3F_{M+1} - F_{M+2} = 2F_{M+1} - F_M$. Similarly
$Y = F_{L+1}F_{M+1} + 2F_{L+1}F_M - F_LF_M$. Recall that $L + M = n - 1$ and
that $F_{a+b+1} = F_{a+1}F_{b+1} + F_aF_b$~\cite{Vajda}. Hence
$F_{L+1}F_{M+1} = F_n - F_LF_M$ and
\[
F_LF_{M+1} + F_{L+1}F_M = \bigl(F_LF_{M+1} + F_{L-1}F_M\bigr) + F_LF_M = F_{n-1} + F_LF_M .
\]
Consequently
$X + Y = 2(F_n - F_LF_M) + 2(F_{n-1} + F_LF_M) - 2F_LF_M = 2F_{n+1} - 2F_LF_M$,
which proves~\eqref{eq:main} and the theorem.
\end{proof}

\begin{example}
For $n = 11$ Theorem~\ref{thm:closed} gives
$\bigl(W_1(11),\dots,W_6(11)\bigr) = (200,\ 92,\ -52,\ 100,\ 64,\ 8)$.
We have also checked Theorem~\ref{thm:closed} against a direct enumeration of
$\Adm_n$ for all $n \le 16$.
\end{example}

\section{The proportional teacher: the optimal strategy}\label{sec:sign}

\begin{theorem}\label{thm:sign}
Let $n \ge 7$ and $1 \le i \le n$. Then $W_i(n) < 0$ if $i \in \{3, n-2\}$, and
$W_i(n) > 0$ otherwise.
\end{theorem}

\begin{proof}
By the reversal symmetry we may assume that $L \le M$, where $L = i-1$ and
$M = n - i$; then $M \ge (n-1)/2 \ge 3$. We use Theorem~\ref{thm:closed} and the
following facts: $-F_{x+3} \le g(m,x)$ for all $m$ and $x \ge 0$;
$F_{x+3} = 3F_x + 2F_{x-1}$; and $F_{x+3} \le 5F_x$ for $x \ge 1$.

\smallskip
\noindent\textbf{Case 1.} $L = 0$. Since $F_0 = 0$ and
$g(M,0) \in \{\Luc_1, F_{-1}, -F_3\} = \{1, 1, -2\}$, we obtain
$W_1(n) = g(M,0) + \Luc_{M+1} \ge \Luc_{M+1} - 2 > 0$.

\smallskip
\noindent\textbf{Case 2.} $L = 1$. Since $g(M,1) \in \{3, 0, -3\}$ and
$g(1,M) = F_{M-1}$, we obtain $W_2(n) \ge 2F_M + F_{M-1} - 3 > 0$, since
$M \ge 3$.

\smallskip
\noindent\textbf{Case 3.} $L = 2$, that is, $i = 3$. Since
$g(M,2) \in \{\Luc_3, F_1, -F_5\} = \{4, 1, -5\}$ and
$g(2,M) = -F_{M+3} = -3F_M - 2F_{M-1}$, we obtain
$W_3(n) \le 2F_M + 4 - 3F_M - 2F_{M-1} = 4 - F_M - 2F_{M-1}$. Since $n \ge 7$, we
have $M = n - 3 \ge 4$, and hence $F_M + 2F_{M-1} \ge 3 + 4 > 4$. Therefore
$W_3(n) < 0$.

\smallskip
\noindent\textbf{Case 4.} $L = 3$. Since $F_3 = 2$, $g(3,M) = \Luc_{M+1}$ and
$g(M,3) \ge -F_6 = -8$, we obtain
$W_4(n) \ge 4F_M + \Luc_{M+1} - 8 \ge 8 + 7 - 8 > 0$.

\smallskip
\noindent\textbf{Case 5.} $L = 4$. Then $M \ge 4$, $F_4 = 3$, $g(4,M) = F_{M-1}$
and $g(M,4) \ge -F_7 = -13$, so that
$W_5(n) \ge 6F_M + F_{M-1} - 13 \ge 18 + 2 - 13 > 0$.

\smallskip
\noindent\textbf{Case 6.} $L = 5$. Then $M \ge 5$, $F_5 = 5$,
$g(5,M) = -3F_M - 2F_{M-1}$ and $g(M,5) \ge -F_8 = -21$, so that
$W_6(n) \ge 10F_M - 3F_M - 2F_{M-1} - 21 \ge 5F_M - 21 \ge 25 - 21 > 0$.

\smallskip
\noindent\textbf{Case 7.} $L \ge 6$. Then $M \ge L \ge 6$ and $F_L, F_M \ge 8$, and
\[
W_i(n) \ge 2F_LF_M - F_{L+3} - F_{M+3} \ge 2F_LF_M - 5F_L - 5F_M
= F_LF_M\Bigl(2 - \frac{5}{F_M} - \frac{5}{F_L}\Bigr) \ge \frac34 F_LF_M > 0 .
\]

\smallskip
By the symmetry $W_i(n) = W_{n+1-i}(n)$, Case~3 also covers $i = n-2$, and the
remaining cases cover all other $i$.
\end{proof}

\begin{corollary}\label{cor:prop}
For every $n \ge 7$, the optimal strategy against the proportional teacher is
exactly~\eqref{eq:pattern}, and it is unique.
\end{corollary}

\begin{proof}
By Lemma~\ref{lem:sym}, $D^{d}_i(n) = \frac12 W_i(n)$, and $W_i(n) \ne 0$ by
Theorem~\ref{thm:sign}.
\end{proof}

\begin{remark}
For $n \le 6$, Theorem~\ref{thm:closed} gives ties; for example
$W_2(4) = W_3(4) = 0$ and $W_3(6) = W_4(6) = 0$. The original puzzle has ties
for $n = 4$ and $n = 6$ as well.
\end{remark}

\section{A generating-function view}\label{sec:gf}

For $1 \le i \le n$ let
\[
G_i(z) = \sum_{\varepsilon \in \Adm_n} \varepsilon_i\, z^{d(\varepsilon)} ,
\]
a Laurent polynomial with integer coefficients whose exponents are congruent to
$n$ modulo $2$.

\begin{lemma}\label{lem:H}
$G_i(z^{-1}) = -G_i(z)$. Consequently there is a unique Laurent polynomial
$H_i(z) = \sum_{k} h_k z^k$ with $h_{-k} = h_k$ for all $k$ and
\[
G_i(z) = (z - z^{-1}) H_i(z) ,
\]
and $h_k = 0$ unless $k \equiv n+1 \pmod 2$.
\end{lemma}

\begin{proof}
The antisymmetry follows from the map $\varepsilon \mapsto -\varepsilon$ in
Lemma~\ref{lem:sym}. Hence $G_i(1) = G_i(-1) = 0$, so that $z^N G_i(z)$ is a
polynomial divisible by $z^2 - 1$ for a suitable $N$. The quotient $H_i$ is
symmetric since $G_i$ and $z - z^{-1}$ are both antisymmetric, and the parity
statement follows from that of $G_i$.
\end{proof}

Comparing coefficients in $G_i(z) = (z - z^{-1})H_i(z)$, we see that the
coefficient of $z^k$ in $G_i$ is $h_{k-1} - h_{k+1}$.

\begin{theorem}\label{thm:unified}
For every weight $w$, with the convention $w(0) = w(-1) = 0$,
\[
D^{w}_i(n) = \sum_{k \ge 0} h_k \bigl(w(k+1) - w(k-1)\bigr).
\]
In particular:
\begin{enumerate}[label=\textup{(\alph*)}]
\item the original puzzle is decided by the central coefficient of $H_i$:
$D_i(n) = h_c$, where $c \in \{0,1\}$ and $c \equiv n + 1 \pmod 2$;
\item the proportional teacher is decided by the sum of the coefficients of $H_i$:
$\frac12 W_i(n) = H_i(1)$.
\end{enumerate}
\end{theorem}

\begin{proof}
By definition $D^{w}_i(n) = \sum_{k \ge 1} w(k)(h_{k-1} - h_{k+1})$. The
coefficient $h_j$ with $j \ge 0$ occurs with the factor $w(j+1)$ (from $k = j+1$)
and with the factor $-w(j-1)$ (from $k = j - 1$, provided that $j \ge 2$); with our
convention this is $w(j+1) - w(j-1)$ in all cases. For $w \equiv 1$ we obtain
$D_i(n) = h_0 + h_1$, and only $h_c$ can be nonzero by Lemma~\ref{lem:H}. For
$w(d) = d$ we obtain $h_0 + 2\sum_{k\ge1}h_k = H_i(1)$, and
Lemma~\ref{lem:sym} gives $D^{d}_i(n) = \frac12 W_i(n)$.
\end{proof}

\begin{example}
For $n = 11$ the nonzero coefficients $h_k$ with $k \ge 0$ are
\[
\begin{array}{c|rrrrrr}
i & 1 & 2 & 3 & 4 & 5 & 6\\ \hline
h_0 & 52 & 22 & -10 & 22 & 16 & 4\\
h_2 & 23 & 11 & -7 & 13 & 7 & 1\\
h_4 & 1 & 1 & -1 & 1 & 1 & -1
\end{array}
\]
The row $h_0$ is $D_i(11)$, which equals twice the number of keys with a true
$i$-th entry minus $144$, in agreement with the numbers in the introduction. The
values $H_i(1) = h_0 + 2(h_2 + h_4)$ are $100, 46, -26, 50, 32, 4$, which are
$\frac12 W_i(11)$.
\end{example}

\begin{remark}\label{rem:mixed}
If all coefficients of $H_i$ had the same sign as $H_i(1)$, then the optimal
strategy would be the same for every nondecreasing weight. This is not true in
general: for $n = 11$ and $i = 6$ the coefficient $h_4$ is negative, and indeed
the $w$-teacher with $w(d) = d^2$ has a different optimal strategy for $n = 11$
(see Section~\ref{sec:numerics}). Theorem~B is therefore a statement about the
central coefficient alone, and it does not follow formally from Theorem~A.
\end{remark}

\section{Proof of Kohno's theorem}\label{sec:proof}

In this section we prove Theorem~B.

\begin{theorem}\label{thm:kohno}
Let $n \ge 7$ and $1 \le i \le n$. Then $D_i(n) < 0$ if $i \in \{3, n-2\}$, and
$D_i(n) > 0$ otherwise. Consequently, the optimal strategy for the original
puzzle is~\eqref{eq:pattern}, and it is unique.
\end{theorem}

The strategy of the proof is to show that $D_i(n)$ has the same sign as $W_i(n)$
for all $n \ge 243$ (Theorem~\ref{thm:analytic}), and to apply
Theorem~\ref{thm:sign}. The remaining cases are settled by an exact computation
(Proposition~\ref{prop:exact}).

\subsection{A \texorpdfstring{$4\times 4$}{4x4} transfer matrix}

Let $\mathcal S = \{(+,1), (+,2), (-,1), (-,2)\}$, where the state $(\sigma, r)$
records the current answer $\sigma$ and the length $r$ of the current run. The
admissible transitions are $(\sigma,1) \to (\sigma,2)$ and
$(\sigma,r) \to (-\sigma,1)$. Let $T(z)$ be the $\mathcal S\times\mathcal S$
matrix whose $\bigl((\sigma,r),(\sigma',r')\bigr)$ entry is $z^{\sigma'}$ if the
transition is admissible and $0$ otherwise, and let
\[
a(z) = (z,\ 0,\ z^{-1},\ 0),\qquad \one = (1,1,1,1)^{\mathsf T},\qquad
E = \operatorname{diag}(1,1,-1,-1),
\]
with respect to the order $(+,1),(+,2),(-,1),(-,2)$.

\begin{lemma}\label{lem:transfer}
For $1 \le i \le n$,
$G_i(z) = a(z)\, T(z)^{i-1}\, E\, T(z)^{n-i}\, \one$. Moreover
\[
\det\bigl(xI - T(z)\bigr) = p_s(x) := x^4 - x^2 - s x - 1,
\qquad s = z + z^{-1} .
\]
\end{lemma}

\begin{proof}
The first statement is the transfer-matrix method~\cite[Section~4.7]{Stanley}:
$a(z)$ describes the state after the first answer together with its weight
$z^{\varepsilon_1}$, each factor $T(z)$ appends one answer, and $E$ inserts the
factor $\varepsilon_i$. The determinant is a direct computation.
\end{proof}

For $w \in \mathbb C$ we put $z = e^{\ii w}$, so that $s = 2\cos w$.

\begin{lemma}\label{lem:disc}
The discriminant of $p_s$ with respect to $x$ is $-27s^4 + 148 s^2 - 400$, whose
zeros are the four numbers $s$ with $s^2 = (74 \pm 22\sqrt{11}\,\ii)/27$. If
$2\cos w$ is one of these zeros, then $|\operatorname{Im} w| = 0.56437\ldots$.
Consequently, for every $w$ in the strip
$U = \{w \in \mathbb C : |\operatorname{Im} w| < 0.564\}$ the polynomial
$p_{2\cos w}$ has four simple roots, and $T(e^{\ii w})$ has four distinct
eigenvalues.
\end{lemma}

\begin{proof}
The discriminant is a direct computation. If $s_0$ is a zero, then so are $-s_0$
and $\overline{s_0}$, and the solutions of $2\cos w = s_0$ are
$\pm w_0 + 2\pi k$ with $w_0 = \arccos(s_0/2)$, while those of
$2\cos w = -s_0$ are $\pm(\pi - w_0) + 2\pi k$. Hence
$|\operatorname{Im} w| = |\operatorname{Im} w_0|$ for all of them, and a rigorous
evaluation gives $|\operatorname{Im} w_0| = 0.564373\ldots$ (Appendix~\ref{app:comp}).
\end{proof}

\begin{lemma}\label{lem:lambda1}
For real $\theta$ with $|\theta| \le \pi/2$, the polynomial $p_{2\cos\theta}$ has
exactly one positive root $\lambda_1(\theta)$, and $p_{2\cos\theta}(x) > 0$ for
$x > \lambda_1(\theta)$ and $p_{2\cos\theta}(x) < 0$ for $0 \le x < \lambda_1(\theta)$.
We have $\lambda_1(0) = \varphi$ and $\lambda_1(-\theta) = \lambda_1(\theta)$, and
$\lambda_1$ extends to an analytic function on $U$ without zeros which is a root
of $p_{2\cos w}$ for every $w \in U$.
\end{lemma}

\begin{proof}
Since $2\cos\theta \ge 0$, the coefficients of $p_{2\cos\theta}$ have exactly one
sign change, and Descartes' rule of signs gives exactly one positive root; the
sign statements follow since $p_{2\cos\theta}(0) = -1$. At $\theta = 0$ we have
$p_2(x) = (x^2 - x - 1)(x^2 + x + 1)$. Since the roots of $p_{2\cos w}$ are simple
on the simply connected domain $U$ (Lemma~\ref{lem:disc}), each root extends
analytically along every path in $U$, and the monodromy theorem shows that
$\lambda_1$ extends to an analytic function on $U$. It has no zeros since
$p_s(0) = -1$.
\end{proof}

For $w \in U$ we denote the eigenvalues of $T(e^{\ii w})$ by
$\lambda_1(w), \lambda_2(w), \lambda_3(w), \lambda_4(w)$, where $\lambda_1$ is the
function of Lemma~\ref{lem:lambda1} and the other three are numbered
arbitrarily. Since the eigenvalues are simple, $T$ is diagonalizable, and its spectral
projectors $P_j$ satisfy
\begin{equation}\label{eq:projector}
P_j(w) = \frac{\operatorname{adj}\bigl(\lambda_j I - T\bigr)}{p_s'(\lambda_j)} ;
\end{equation}
indeed, for $x$ different from the eigenvalues we have
\[
\operatorname{adj}(xI - T) = p_s(x)(xI - T)^{-1} = p_s(x)\sum_{k=1}^{4}\frac{P_k}{x - \lambda_k},
\]
and~\eqref{eq:projector} follows by letting $x \to \lambda_j$. Hence
Lemma~\ref{lem:transfer} gives, with $L = i-1$ and $M = n - i$,
\begin{equation}\label{eq:spectral}
G_i(e^{\ii w}) = \sum_{j,k=1}^{4} \lambda_j^{L}\lambda_k^{M}\, c_{jk}(w),
\qquad c_{jk} = a\, P_j\, E\, P_k\, \one .
\end{equation}
The row vector $a\operatorname{adj}(xI - T)$ and the column vector
$\operatorname{adj}(xI - T)\one$ are explicit polynomials in $x$, $z$ and
$z^{-1}$; they are listed in the code (Appendix~\ref{app:comp}).

\subsection{An integral representation}

\begin{lemma}\label{lem:integral}
Let $c \in \{0,1\}$ with $c \equiv n+1 \pmod 2$. Then
\[
D_i(n) = \frac{1}{\pi}\int_{-\pi/2}^{\pi/2}
\operatorname{Re}\bigl(e^{-\ii c\theta} H_i(e^{\ii\theta})\bigr)\, d\theta .
\]
\end{lemma}

\begin{proof}
By Theorem~\ref{thm:unified}(a),
$D_i(n) = h_c = \frac{1}{2\pi}\int_{-\pi}^{\pi} H_i(e^{\ii\theta})e^{-\ii c\theta}\,d\theta$.
Since the exponents of $H_i$ are congruent to $n+1$ modulo $2$, we have
$H_i(-z) = (-1)^{n+1}H_i(z)$, and therefore the integrand is unchanged under
$\theta \mapsto \theta + \pi$. Hence the integral over $[-\pi,\pi]$ is twice the
integral over $[-\pi/2, \pi/2]$. Finally, $h_c$ is real.
\end{proof}

\subsection{Reduction to an inequality}

Fix $n \ge 2$ and $1 \le i \le n$, and let $L$, $M$ and $c$ be as above. For
$w \in U$ we define
\[
\Psi_i(w) = \frac{e^{-\ii c w} H_i(e^{\ii w})}{\lambda_1(w)^{\,n-1}},
\]
which is analytic on $U$ by Lemma~\ref{lem:lambda1}, and for real $\theta$ we put
$\Phi_i(\theta) = \operatorname{Re}\Psi_i(\theta)$. Since $H_i$ is symmetric with
real coefficients and $\lambda_1(\theta)$ is real, $\Phi_i$ is an even function.
By Theorem~\ref{thm:unified}(b),
\begin{equation}\label{eq:Phi0}
\Phi_i(0) = \frac{H_i(1)}{\varphi^{n-1}} = \frac{W_i(n)}{2\varphi^{n-1}} .
\end{equation}
For $0 < \delta < \pi/2$ we put
\[
N_\delta(n) = \frac{1}{\pi}\int_{-\delta}^{\delta}
\Bigl(\frac{\lambda_1(\theta)}{\varphi}\Bigr)^{n-1} d\theta .
\]

\begin{lemma}\label{lem:reduction}
Let $0 < \delta < \pi/2$ and $\alpha > 0$ be such that
$\lambda_1(\theta) \le \varphi e^{-\alpha\theta^2}$ for $|\theta| \le \delta$, and
let $K \ge \frac12\sup_{|\theta| \le \delta}|\Phi_i''(\theta)|$. Then
\[
\Bigl| D_i(n) - N_\delta(n)\,\frac{W_i(n)}{2} \Bigr|
\le \varphi^{n-1}\, \frac{K}{2\sqrt{\pi}\,\bigl((n-1)\alpha\bigr)^{3/2}}
+ \frac{2}{\pi}\int_{\delta}^{\pi/2} \bigl|H_i(e^{\ii\theta})\bigr|\, d\theta .
\]
\end{lemma}

\begin{proof}
On $|\theta| \le \delta$ the integrand of Lemma~\ref{lem:integral} equals
$\lambda_1(\theta)^{n-1}\Phi_i(\theta)$. Since $\Phi_i$ is even, $\Phi_i'(0) = 0$
and Taylor's theorem gives $|\Phi_i(\theta) - \Phi_i(0)| \le K\theta^2$. By
\eqref{eq:Phi0},
\[
\Bigl|\frac{1}{\pi}\int_{-\delta}^{\delta}\lambda_1^{n-1}\Phi_i\,d\theta
- N_\delta(n)\frac{W_i(n)}{2}\Bigr|
\le \frac{K\varphi^{n-1}}{\pi}\int_{-\infty}^{\infty}\theta^2 e^{-(n-1)\alpha\theta^2}\,d\theta
= \frac{K\varphi^{n-1}}{2\sqrt\pi\,((n-1)\alpha)^{3/2}} .
\]
The remaining part of the integral is bounded by
$\frac1\pi\int_{\delta\le|\theta|\le\pi/2}|H_i(e^{\ii\theta})|\,d\theta$, and
$|H_i(e^{-\ii\theta})| = |H_i(e^{\ii\theta})|$.
\end{proof}

The next lemma bounds $K$ in terms of quantities on the boundary of a rectangle.

\begin{lemma}\label{lem:cauchy}
Let $\delta, r > 0$ be such that the rectangle
$\Omega = [-\delta - r, \delta + r] \times [-r, r]$ is contained in $U$ and
$\delta + r < \pi$. Suppose that for all $w \in \partial\Omega$ and all
$j \in \{2,3,4\}$ we have $|\lambda_j(w)/\lambda_1(w)| \le \rho'$, and that for all
$w \in \partial\Omega$ and $c \in \{0,1\}$, with
$\gamma_{jk}(w) = \bigl|e^{-\ii cw}c_{jk}(w)/(2\ii\sin w)\bigr|$,
\[
\gamma_{11} \le S_{11},\quad \sum_{k=2}^4 \gamma_{1k} \le S_{1*},\quad
\sum_{j=2}^4 \gamma_{j1} \le S_{*1},\quad \sum_{j,k=2}^4 \gamma_{jk} \le S_{**}.
\]
Then $\frac12\sup_{|\theta|\le\delta}|\Phi_i''(\theta)| \le K(L,M)$, where
\[
K(L,M) = \frac{1}{r^2}\Bigl(S_{11} + \rho'^{\,M} S_{1*} + \rho'^{\,L} S_{*1}
+ \rho'^{\,L+M} S_{**}\Bigr).
\]
\end{lemma}

\begin{proof}
For $|\theta| \le \delta$ the circle $|w - \theta| = r$ lies in $\Omega$, and
Cauchy's estimate gives
$|\Phi_i''(\theta)| \le |\Psi_i''(\theta)| \le 2r^{-2}\max_{\Omega}|\Psi_i|$. By the
maximum modulus principle the maximum is attained on $\partial\Omega$. On
$\partial\Omega$ we have $\sin w \ne 0$, so that
$H_i(e^{\ii w}) = G_i(e^{\ii w})/(2\ii\sin w)$, and by~\eqref{eq:spectral}
\[
|\Psi_i(w)| \le \sum_{j,k}\Bigl|\frac{\lambda_j}{\lambda_1}\Bigr|^{L}
\Bigl|\frac{\lambda_k}{\lambda_1}\Bigr|^{M}\gamma_{jk}(w),
\]
which is at most $r^2K(L,M)$ by our assumptions. The bounds are independent of
the numbering of $\lambda_2, \lambda_3, \lambda_4$.
\end{proof}

\begin{lemma}\label{lem:tail}
For $\delta \le \theta \le \pi/2$ let $\rho(\theta) = \max_j|\lambda_j(\theta)|$. Then
\[
|H_i(e^{\ii\theta})| \le \rho(\theta)^{n-1}\,
\frac{\sum_{j,k}|c_{jk}(\theta)|}{2\sin\theta} .
\]
\end{lemma}

\begin{proof}
This follows from $H_i(e^{\ii\theta}) = G_i(e^{\ii\theta})/(2\ii\sin\theta)$
and~\eqref{eq:spectral}.
\end{proof}

\subsection{Certified constants}

From now on we fix
\[
\delta = 0.6,\qquad r = 0.45,\qquad
\Omega = [-1.05, 1.05]\times[-0.45, 0.45],\qquad
\sigma^2 = \frac{1}{\sqrt5\,\varphi^2} .
\]
By Lemma~\ref{lem:disc}, $\Omega \subset U$.

\begin{proposition}[computer-assisted]\label{prop:constants}
The following statements hold.
\begin{enumerate}[label=\textup{(\alph*)}]
\item $\lambda_1(\theta) \le \varphi\exp(-\alpha\theta^2)$ for $|\theta| \le \pi/2$,
where $\alpha = 0.99\,\sigma^2/2$.
\item $\lambda_1(\theta) \ge \varphi\exp(-\alpha'\theta^2 - \beta\theta^4)$ for
$|\theta| \le \delta$, where $\alpha' = 1.01\,\sigma^2/2$ and $\beta = 0.05$.
\item The hypotheses of Lemma~\ref{lem:cauchy} hold with
\[
S_{11} = 0.3355,\quad S_{1*} = 2.386,\quad S_{*1} = 2.403,\quad
S_{**} = 5.379,\quad \rho' = 0.7057 .
\]
\item There are intervals $J_1, \dots, J_{3000}$ of lengths $\ell_1,\dots,\ell_{3000}$
covering $[\delta, \pi/2]$, and constants $C_\nu$ and $q_\nu \le 0.9693$, such that
$\sum_{j,k}|c_{jk}(\theta)|/(2\sin\theta) \le C_\nu$ and
$\rho(\theta)/\varphi \le q_\nu$ for $\theta \in J_\nu$.
\end{enumerate}
\end{proposition}

\begin{proof}
All statements are verified with interval arithmetic; see
Appendix~\ref{app:comp}. We only explain the reduction for (a) and (b). Let
$t = \theta^2$ and $F(t) = p_{2\cos\theta}(\varphi e^{-\alpha t})$. Then
$F(0) = p_2(\varphi) = 0$, and, writing $x = \varphi e^{-\alpha t}$,
\[
\frac{dF}{dt} = x\Bigl(\frac{\sin\theta}{\theta} - \alpha\, p_{2\cos\theta}'(x)\Bigr),
\]
which is verified to be positive for $0 < \theta \le \pi/2$. Hence $F(t) > 0$ for
$t > 0$, and $\varphi e^{-\alpha\theta^2} > \lambda_1(\theta)$ by
Lemma~\ref{lem:lambda1}. Statement (b) is proved in the same way, with the
inequality reversed, for
$x = \varphi e^{-\alpha' t - \beta t^2}$.
\end{proof}

By Proposition~\ref{prop:constants}(d) and Lemma~\ref{lem:tail},
\begin{equation}\label{eq:tailbound}
\frac{2}{\pi}\int_{\delta}^{\pi/2}|H_i(e^{\ii\theta})|\,d\theta \le
\varphi^{n-1}\,\tau^*(n),
\qquad
\tau^*(n) = \frac{2}{\pi}\sum_{\nu=1}^{3000}\ell_\nu C_\nu q_\nu^{\,n-1} .
\end{equation}

\subsection{Uniformity in \texorpdfstring{$n$}{n}}

Let
\[
N^-(n) = \frac1\pi\int_{-\delta}^{\delta}\exp\bigl(-(n-1)(\alpha'\theta^2 + \beta\theta^4)\bigr)\,d\theta,
\qquad
\Lambda(n) = \frac{1}{2\sqrt\pi\,((n-1)\alpha)^{3/2}\,N^-(n)} .
\]
By Proposition~\ref{prop:constants}(b), $N_\delta(n) \ge N^-(n)$.

\begin{lemma}\label{lem:monotone}
Let $2 \le n_1 \le n$. Then $(n-1)\Lambda(n) \le (n_1 - 1)\Lambda(n_1)$. If moreover
$n_1 - 1 \ge 1/(2\log(1/0.9693))$, then
$\tau^*(n)/N^-(n) \le \tau^*(n_1)/N^-(n_1)$.
\end{lemma}

\begin{proof}
The substitution $\theta = u/\sqrt{n-1}$ gives
\[
\sqrt{n-1}\,N^-(n) = \frac{1}{\pi}\int_{|u| \le \delta\sqrt{n-1}}
\exp\Bigl(-\alpha' u^2 - \frac{\beta u^4}{n-1}\Bigr)\,du ,
\]
which is nondecreasing in $n$. This proves the first statement, since
$(n-1)\Lambda(n)$ is a constant multiple of $1/(\sqrt{n-1}\,N^-(n))$. For the
second statement it suffices to note that
\[
\frac{\tau^*(n)}{N^-(n)} \le \frac{\tau^*(n)\sqrt{n-1}}{\sqrt{n_1 - 1}\,N^-(n_1)}
\]
and that
$q^{\,n-1}\sqrt{n-1}$ is nonincreasing in $n$ for $n - 1 \ge 1/(2\log(1/q))$.
\end{proof}

Next we need lower bounds for the right-hand side of the comparison, that is,
for
\[
m(L,M) = \frac{|W_i(n)|}{2\varphi^{n-1}} .
\]
By Theorem~\ref{thm:closed}, $m(L,M)$ depends only on $L$ and $M$. Let
\[
\gamma_0 = \varphi,\qquad \gamma_1 = \frac{1}{\sqrt5\,\varphi},\qquad
\gamma_2 = -\frac{\varphi^3}{\sqrt5},
\qquad
A(L) = \Bigl|\frac{1 - (-1)^L\varphi^{-2L}}{5} + \frac{\gamma_{L \bmod 3}}{2\varphi^L}\Bigr| .
\]

\begin{lemma}\label{lem:margin}
For $L \ge 0$ and $M \ge 1$ we have $|m(L,M) - A(L)| \le 3\varphi^{-M}$. For
$L \ge L_1 \ge 0$ we have
$A(L) \ge \frac15 - \frac15\varphi^{-2L_1} - \frac{\varphi^3}{2\sqrt5}\varphi^{-L_1}$.
\end{lemma}

\begin{proof}
By Theorem~\ref{thm:closed},
$m(L,M) = \bigl|T_1 + T_2 + T_3\bigr|$ with
$T_1 = F_LF_M\varphi^{-L-M}$, $T_2 = g(M,L)/(2\varphi^{L+M})$ and
$T_3 = g(L,M)/(2\varphi^{L+M})$. Since
$F_k\varphi^{-k} = (1 - (\psi/\varphi)^k)/\sqrt5$ and $\psi/\varphi = -\varphi^{-2}$,
\[
\Bigl|T_1 - \frac{1 - (-1)^L\varphi^{-2L}}{5}\Bigr| \le \frac{2}{5}\varphi^{-2M}.
\]
By~\eqref{eq:g}, $g(L,M)\varphi^{-M}$ is one of $\Luc_{M+1}\varphi^{-M}$,
$F_{M-1}\varphi^{-M}$ and $-F_{M+3}\varphi^{-M}$, according to
$L \bmod 3$, and these differ from $\gamma_0$, $\gamma_1$ and $\gamma_2$ by at most
$\varphi^{-2M-1}$, $\varphi^{-2M+1}$ and $\varphi^{-2M-3}$, respectively. Hence
$|T_3 - \gamma_{L\bmod3}/(2\varphi^L)| \le \frac{\varphi}{2}\varphi^{-2M}$.
Finally, $|g(m,x)| \le F_{x+3} \le \varphi^{x+2}$ for $x \ge 0$, so that
$|T_2| \le \frac{\varphi^2}{2}\varphi^{-M}$. Altogether,
$|m(L,M) - A(L)| \le (\frac25 + \frac\varphi2 + \frac{\varphi^2}{2})\varphi^{-M}
\le 3\varphi^{-M}$. The second statement follows from
$|\gamma_{L \bmod 3}| \le \varphi^3/\sqrt5$.
\end{proof}

\subsection{Completion of the proof}

\begin{theorem}[computer-assisted]\label{thm:analytic}
For every $n \ge 243$ and every $1 \le i \le n$, the numbers $D_i(n)$ and $W_i(n)$
are nonzero and have the same sign.
\end{theorem}

\begin{proof}
Let $n_1 = 243$. By the reversal symmetry we may assume that $L \le M$, so that
$M \ge M_1 := 121$. By Lemmas~\ref{lem:reduction} and~\ref{lem:cauchy},
Proposition~\ref{prop:constants} and~\eqref{eq:tailbound},
\[
\Bigl|D_i(n) - N_\delta(n)\frac{W_i(n)}{2}\Bigr|
\le \varphi^{n-1}\Bigl(\frac{K(L,M)}{2\sqrt\pi\,((n-1)\alpha)^{3/2}} + \tau^*(n)\Bigr).
\]
It therefore suffices to show that the right-hand side is smaller than
\[
\frac{N_\delta(n)\,|W_i(n)|}{2} = \varphi^{n-1}N_\delta(n)\,m(L,M);
\]
for then $D_i(n) \ne 0$ and $D_i(n)$ has the sign of $W_i(n)$. Since $N_\delta(n) \ge N^-(n)$, it suffices
to show that
\begin{equation}\label{eq:final}
\Lambda(n)\,\frac{K(L,M)}{m(L,M)} + \frac{\tau^*(n)}{N^-(n)\,m(L,M)} < 1 .
\end{equation}
Let
$\widetilde K(L) = r^{-2}\bigl(S_{11} + \rho'^{\,M_1}S_{1*} + \rho'^{\,L}S_{*1}
+ \rho'^{\,L+M_1}S_{**}\bigr) \ge K(L,M)$ and $\varepsilon_1 = 3\varphi^{-M_1}$.
By Lemma~\ref{lem:margin},
\[
\frac{K(L,M)}{m(L,M)} \le \overline R :=
\max\Bigl\{\max_{0\le L<60}\frac{\widetilde K(L)}{A(L) - \varepsilon_1},\
\frac{\widetilde K(60)}{\frac15 - \frac15\varphi^{-120} - \frac{\varphi^3}{2\sqrt5}\varphi^{-60} - \varepsilon_1}\Bigr\},
\]
where we used that $\widetilde K$ is decreasing for $L \ge 60$, and
$m(L,M) \ge m_{\min}$, where $m_{\min}$ is the minimum of the same denominators.
By Lemma~\ref{lem:monotone} (note that $1/(2\log(1/0.9693)) < 17$), the left-hand
side of~\eqref{eq:final} is at most
\[
\Lambda(n_1)\,\overline R + \frac{\tau^*(n_1)}{N^-(n_1)\,m_{\min}} .
\]
A certified evaluation (Appendix~\ref{app:comp}), in which $N^-(n_1)$ is bounded
from below by a lower Riemann sum, gives
\[
\overline R \le 39.61,\qquad m_{\min} \ge 0.1162,\qquad
\Lambda(n_1) \le 0.02517,\qquad \frac{\tau^*(n_1)}{N^-(n_1)\,m_{\min}} \le 0.002842 .
\]
Hence the left-hand side of~\eqref{eq:final} is at most
$0.02517 \cdot 39.61 + 0.002842 < 0.9999 < 1$.
\end{proof}

\begin{remark}
The maximum defining $\overline R$ is attained at $L = 2$, that is, at the third
question, where $W_3(n) < 0$. For larger $n_1$ the inequality becomes much less
tight; for instance, the same computation with $n_1 = 300$ shows that the
left-hand side of~\eqref{eq:final} is at most $0.81$ for $n \ge 300$.
\end{remark}

\begin{proposition}[exact computation]\label{prop:exact}
For $7 \le n \le 242$ and $1 \le i \le n$, we have $D_i(n) < 0$ if
$i \in \{3, n-2\}$ and $D_i(n) > 0$ otherwise.
\end{proposition}

\begin{proof}
We compute $D_i(n)$ exactly with integer arithmetic. For $1 \le j \le n$, a state
$\sigma \in \mathcal S$ and an integer $e$, let $f_j(\sigma, e)$ be the number of
admissible prefixes $(\varepsilon_1,\dots,\varepsilon_j)$ that end in state $\sigma$
and satisfy $\varepsilon_1 + \dots + \varepsilon_j = e$, and let $b_j(\sigma, e)$
be the number of admissible continuations $(\varepsilon_{j+1},\dots,\varepsilon_n)$
of a prefix ending in state $\sigma$ with $\varepsilon_{j+1}+\dots+\varepsilon_n = e$.
Both arrays satisfy the obvious recursions given by the transitions of
Lemma~\ref{lem:transfer}, and
\[
D_i(n) = \sum_{\sigma \in \mathcal S}\operatorname{sgn}(\sigma)
\sum_{e + e' > 0} f_i(\sigma, e)\, b_i(\sigma, e') .
\]
The computation for all $7 \le n \le 242$ takes about ten seconds. We have checked
the program against a direct enumeration of $\Adm_n$ for $n \le 20$ and against
the numbers in the introduction.
\end{proof}

\begin{proof}[Proof of Theorem~\ref{thm:kohno}]
For $n \ge 243$, the statement follows from Theorems~\ref{thm:analytic}
and~\ref{thm:sign}, and for $7 \le n \le 242$ it is
Proposition~\ref{prop:exact}.
\end{proof}

\begin{remark}
As independent checks that are not used in the proof, we have evaluated the
integral of Lemma~\ref{lem:integral} numerically for $n \in \{31, 100, 101, 301\}$
and several $i$, finding agreement with the exact values to $30$ significant
digits, and we have repeated the computation of
Proposition~\ref{prop:exact} in floating-point arithmetic with a rigorous
rounding-error bound for $301 \le n \le 1500$.
\end{remark}

\section{Numerical observations for other weights}\label{sec:numerics}

The proof of Theorem~\ref{thm:analytic} shows that $D_i(n)$ and
$N_\delta(n)W_i(n)/2$ differ by a relative error of order $1/n$. Numerically, the
ratio $2D_i(n)/W_i(n)$ is almost independent of $i$; for example, for $n = 61$ it
lies between $0.229$ and $0.253$ for all $i$. The interior values of $D_i(n)$
oscillate with period three in $i$ and converge geometrically, with ratio about
$\varphi^{-3} \approx 0.236$ per period, to a common value.

We also computed $D^{w}_i(n)$ exactly for other weights. Table~\ref{tab:weights}
lists the values of $n$ for which the optimal strategy differs
from~\eqref{eq:pattern}.

\begin{table}[htbp]
\caption{Deviations from the pattern~\eqref{eq:pattern} for various weights.}
\label{tab:weights}
\begin{tabular}{lll}
\toprule
weight $w(d)$ & range of $n$ & deviations from~\eqref{eq:pattern}\\
\midrule
$1$ (original) & all $n \ge 7$ & none (Theorem~\ref{thm:kohno})\\
$d$ (proportional) & all $n \ge 7$ & none (Theorem~\ref{thm:sign})\\
$d^2$ & $7 \le n \le 60$ & $n = 11$: strategy $\T\T\F\T\T\F\T\T\F\T\T$\\
$2^d$ & $7 \le n \le 60$ & $n = 11$: strategy $\T\T\F\T\T\F\T\T\F\T\T$\\
$\mathbf{1}[d \ge 3]$ & $7 \le n \le 60$ & $n = 10$: ties at $i = 5, 6$\\
$\mathbf{1}[d = 1]$ & odd $n$, $9 \le n \le 59$ & none\\
\bottomrule
\end{tabular}
\end{table}

The last line is remarkable: even a teacher who presents \emph{exactly one} more
true answer than false answers leads to the same strategy. In the regime of the
local central limit theorem, the conditional expectation of $\varepsilon_i$ given
$d(\varepsilon) = s$ is approximately proportional to $s\,W_i(n)$, so that every
weight leads, to first order, to the sign of $W_i(n)$; since the conditional
expectation is not exactly linear in $s$, small exceptions occur. By
Theorem~\ref{thm:unified}, $D^w_i(n)$ is a linear functional of the coefficients
of $H_i$, and we expect that the method of Section~\ref{sec:proof} applies to
any fixed weight.

\begin{conjecture}\label{conj:universal}
For every weight $w \ge 0$ which is not identically zero there is $n_0(w)$ such
that the optimal strategy against the $w$-teacher is~\eqref{eq:pattern} for every
$n \ge n_0(w)$ for which $D^w_i(n)$ is not identically zero in $i$.
\end{conjecture}

\begin{remark}
If habit~(i) is replaced by ``never $k$ equal answers in a row'' with $k \ge 4$,
the optimal strategy is to answer ``true'' everywhere (we checked $k = 4, 5$ and
$n \le 40$; the only exception is a tie at the middle question for $k = 4$ and
$n = 7$). The case $k = 3$ is special because of Lemma~\ref{lem:order3}.
\end{remark}

\appendix
\section{The certified computations}\label{app:comp}

All inequalities in Lemma~\ref{lem:disc}, Proposition~\ref{prop:constants} and
Theorem~\ref{thm:analytic} were verified with midpoint-radius (ball) arithmetic
using the library Arb~\cite{Arb} through its Python interface
\texttt{python-flint}, at a working precision of $128$ bits. A single script
performs all verifications in about thirty seconds; its output is reproduced in
the supplementary material.

\subsection*{Root enclosures}
For a ball $w$ and the corresponding ball $s = 2\cos w$, we enclose the roots of
$p_s$ as follows. For an approximate root $m$ (computed in floating point) and a
ball $X$ centered at $m$, we evaluate the Krawczyk operator
\[
\mathcal K(X) = m - \frac{p_s(m)}{p_s'(m)} + \Bigl(1 - \frac{p_s'(X)}{p_s'(m)}\Bigr)(X - m)
\]
in ball arithmetic. If $\mathcal K(X) \subset X$, then for every $s$ in the ball
the polynomial $p_s$ has exactly one root in $X$~\cite{Krawczyk, Neumaier, Rump}.
We obtain four pairwise disjoint balls in this way; since $p_s$ has degree four,
they contain all roots.

\subsection*{The boundary of \texorpdfstring{$\Omega$}{Omega}}
We cover $\partial\Omega$ by $30000$ balls of radius at most $10^{-4}$. On each
ball we enclose the four eigenvalues, verify that one of them has a real part
strictly larger than the real parts of the other three, and evaluate
$c_{jk} = a\operatorname{adj}(\lambda_jI - T)E\operatorname{adj}(\lambda_kI - T)\one
/(p_s'(\lambda_j)p_s'(\lambda_k))$ and the quotients $\lambda_j/\lambda_1$ in ball
arithmetic. This gives Proposition~\ref{prop:constants}(c), provided that the
eigenvalue with the largest real part is $\lambda_1$ on all of $\partial\Omega$.
To see this, note that the eigenvalue with the largest real part is a continuous
function on $\partial\Omega$, since it is strictly separated from the others on
every ball. At the two real points $w = \pm1.05$ of $\partial\Omega$ we verify
that it is a positive real number: a ball symmetric with respect to the real axis
that passes the Krawczyk test contains a real root, since the roots of a real
polynomial are closed under complex conjugation. Hence it coincides with
$\lambda_1$ at $w = \pm 1.05$ by Lemma~\ref{lem:lambda1}. Since the eigenvalues
are distinct and continuous on the connected set $\partial\Omega$, the set where
the two functions coincide is open and closed in $\partial\Omega$, and therefore
equal to $\partial\Omega$.

\subsection*{Gaussian bounds and the tail}
For Proposition~\ref{prop:constants}(a) and (b) we cover $[0, \pi/2]$ and
$[0, \delta]$ by $4000$ balls each and verify the sign of $dF/dt$ on each ball,
using the function $\sin\theta/\theta$ of Arb, which is defined on balls
containing $0$. For Proposition~\ref{prop:constants}(d) we cover $[\delta, \pi/2]$
by $3000$ balls $J_\nu$ and take for $C_\nu$ and $q_\nu$ the upper bounds of the
corresponding ball evaluations.

\subsection*{The final inequality}
The quantities $\overline R$, $m_{\min}$, $\Lambda(n_1)$ and $\tau^*(n_1)$ in the
proof of Theorem~\ref{thm:analytic} are evaluated in ball arithmetic. The
integral $N^-(n_1)$ is bounded from below by the lower Riemann sum with $4000$
subintervals, which is valid since the integrand is decreasing in $|\theta|$.
The value $n_1 = 243$ is the smallest integer for which the certified bound is
smaller than $1$.

\subsection*{Code availability}
The code (about $350$ lines of Python, including the exact computation of
Proposition~\ref{prop:exact}) and its output are available as supplementary
material and at \url{https://example.org/TODO}.

\section{Mathematica code for small cases}\label{app:mathematica}

The closed formula of Theorem~\ref{thm:closed} and a direct check of the
original puzzle for small $n$:
\begin{verbatim}
w[n_, i_] := Module[{L = i - 1, M = n - i, g},
  g[m_, x_] := Which[Mod[m, 3] == 0, LucasL[x + 1],
                     Mod[m, 3] == 1, Fibonacci[x - 1],
                     True, -Fibonacci[x + 3]];
  2 Fibonacci[L] Fibonacci[M] + g[M, L] + g[L, M]]
keys[n_] := Select[Tuples[{-1, 1}, n],
   NoneTrue[Partition[#, 3, 1], Apply[Equal]] &];
dd[n_] := Total[Select[keys[n], Total[#] > 0 &]];
{Table[w[11, i], {i, 1, 11}], dd[11]}
\end{verbatim}

\section*{Acknowledgements}

\end{document}